\documentclass[11pt]{article}
\usepackage{amsmath,amssymb,amsthm}
\usepackage{geometry}
\usepackage{booktabs,array,multirow}
\usepackage{enumitem}
\usepackage[hidelinks,bookmarks=true,bookmarksnumbered=true,unicode=true]{hyperref}
\newcommand{\Prob}{\mathbb{P}}
\newcommand{\E}{\mathbb{E}}
\newcommand{\Pn}{\mathbb{P}_n}
\newcommand{\ind}{\mathbf{1}}
\newcommand{\dif}{\,\mathrm{d}}
\newcommand{\dd}{\mathrm{d}}
\newcommand{\hmu}{\widehat{\mu}_n}
\newcommand{\halpha}{\widehat{\alpha}_n}
\newcommand{\homega}{\widehat{\omega}_n}
\newcommand{\TV}{\mathrm{TV}}
\newtheorem{lemma}{Lemma}[section]
\newtheorem{theorem}{Theorem}[section]
\newtheorem{corollary}{Corollary}[section]

\newtheorem{assumption}{Assumption}[section]
\title{Influence-Function Empirical Likelihood for the Population Mean under Random Left Truncation}
\author{Xianzhu Xiong\\College of Mathematics and Statistics, Fuzhou University}
\date{}
\begin{document}
\maketitle
\begin{abstract}
In the independent random left-truncation model, only individuals with \(T\leq Y\) can be observed. This paper studies empirical likelihood inference for the population mean \(\mu_0=\E_F(Y)\). Taking the product-limit central limit theorem of He (2002) as an external input, we construct an auxiliary vector consisting of a weighted moment term and a risk correction term, whose asymptotic variance is \(\sigma_0^2=\sigma_1^2+\sigma_2^2\). The naive plug-in empirical likelihood (NEL), which treats the estimated weights as known, generally has a log-likelihood ratio converging to a weighted chi-square distribution \(\omega\chi_1^2\) with \(\omega=\sigma_0^2/\sigma_1^2\). We construct the influence-function empirical likelihood (IFEL) and establish an exact zero-mean identity for the centered tail correction. The key to the proof is direct plug-in consistency: after controlling the empirical \(L^2\) error of the weighted scores, we show that the empirical influence-function correction approaches the true influence function in empirical \(L^2\), through a discrete Hardy inequality for the left tail, a Schur operator bound for the right tail, and uniform convergence on fixed compact intervals, thereby obtaining the standard Wilks theorem for IFEL. The square-integrability and absolute integrability of the correction term both follow from three primitive integral conditions, without the higher-order empirical tail condition of Assumption 4.1(i) or the fourth-moment condition of Assumption 4.1(ii) required in the earlier version of this paper. We also derive the standard chi-square limit of the variance-ratio-calibrated NEL (cNEL). Numerical experiments use reproducible R simulations with a fixed random seed, comparing the IFEL, NEL, cNEL and Wald intervals across four error distributions, two truncation designs and three sample sizes; the results show that the improvement of IFEL over the uncalibrated NEL is more pronounced under the high-truncation design, and that the calibrated IFEL, cNEL and Wald intervals have broadly similar coverage probabilities.
\end{abstract}



\section{Introduction}
Random left truncation arises widely in epidemiological cohorts, reliability studies, astronomy and duration analysis. Let the potential variable \(Y\) and the truncation variable \(T\) be independent; an individual is observed only if \(Y\geq T\). The observed sample is therefore not an ordinary random sample from the population distribution \(F\), but a sample from the conditional distribution given the event \(\{Y\geq T\}\). The Lynden--Bell product-limit estimator is the basic tool for estimating \(F\) under left truncation\cite{LyndenBell1971,Woodroofe1985,WangJewellTsai1986}; its asymptotic properties and the associated regression estimators can be found in He (2002) and He and Yang (2003)\cite{He2002,HeYang2003}. The influence curve for randomly truncated data and the asymptotic variance of estimators such as the mean were studied by Chao (1987); Stute and Wang (2008) established an independent asymptotic representation for Lynden--Bell integrals\cite{Chao1987,StuteWang2008}. We do not claim the influence curve of the population mean or its asymptotic variance as original contributions of this paper. It should be emphasized that the first-order Stute--Wang representation does not directly imply the sample second-moment consistency of the empirically weighted pseudo-observations over the whole support; this is precisely the technical problem that this paper has to solve independently.

Empirical likelihood was introduced by Owen and extended to general estimating equations\cite{Owen1988,Owen1990,QinLawless1994}. For left-truncated data, existing work covers the truncation probability, conditional densities, conditional quantiles and related parameters\cite{ShenHe2006,Liang2010,LiangDeUna2012,KongLiang2020}. This paper focuses on the population mean, a global parameter estimated at the root-\(n\) rate. For such parameters, the estimation error of the product-limit weights may enter the first-order asymptotic expansion and cannot simply be treated as known constants when constructing the empirical likelihood.

The main contributions of this paper are as follows.
\begin{enumerate}[label=(\arabic*),leftmargin=3em,itemsep=0.2em]
\item Within the framework of the random-truncation central limit theorem of He (2002), we adopt the existing variance decomposition \(\sigma_0^2=\sigma_1^2+\sigma_2^2\) for the mean and provide a computable risk-compensated auxiliary function that is convenient for empirical likelihood plug-in.
\item Under the corresponding empirical moment conditions, we prove that the limit of the naive plug-in empirical likelihood is in general \(\omega\chi_1^2\) with \(\omega=\sigma_0^2/\sigma_1^2\geq1\), and explain its potential undercoverage mechanism.
\item We construct the centered influence-function empirical likelihood. The proof does not rely on an unverified second-order equivalence between the centered and uncentered corrections, but establishes the \(L^2\) plug-in consistency of the empirical influence function directly. Technically, the left tail is controlled by an ordered risk-set lower bound together with a discrete Hardy inequality, the right tail by a relative risk-set lower bound together with a Schur operator bound, and the intermediate compact interval by uniform convergence of empirical distributions.
\item Reproducible R simulations with a fixed random seed compare the IFEL, NEL, cNEL and Wald intervals, and the applicability boundary between the simulation design and the theoretical moment conditions is examined explicitly. For the standardized \(t_3\) error, we point out that the Cauchy-type truncation left tail sits at the critical case where the weighted second moment diverges logarithmically; a polynomial truncation left tail of \(-|C|^2\) type is provided as a feasible modified design for a future formal computation.
\end{enumerate}

\section{Model and product-limit estimation}
Let \((Y,T)\) be independent with continuous distribution functions \(F\) and \(G\), respectively. Denote
\[
\alpha=\Prob(Y\geq T)>0,\qquad S(y)=1-F(y),\qquad \mu_0=\int yF(\dif y).
\]
The observed sample is denoted by \((U_i,V_i)_{i=1}^n\) with \(U_i\geq V_i\). The observation distribution \(P^*\) satisfies
\begin{equation}
P^*(\dif u,\dif v)=\alpha^{-1}\ind(v\leq u)F(\dif u)G(\dif v).
\end{equation}
Its marginals are
\[
F^*(\dif u)=\frac{G(u)}{\alpha}F(\dif u),\qquad
G^*(\dif v)=\frac{S(v)}{\alpha}G(\dif v).
\]
Define the risk function
\begin{equation}
R(s)=\Prob(V\leq s\leq U)=\frac{G(s)S(s)}{\alpha}.\label{eq:risk}
\end{equation}

\begin{lemma}[Removal of the non-identifiable right-hand mass]\label{lem:normalize}
	Since \(Y\leq b_F\) almost surely, the mass of the truncation distribution \(G\) to the right of \(b_F\) never appears in any observation and is therefore non-identifiable; it can be removed without changing any observable quantity. Let \(c=G(b_F-)\in(0,1]\), define \(\widetilde G(s)=G(s)/c\) on \((-\infty,b_F)\), set \(\widetilde G(s)=1\) on \([b_F,+\infty)\), and put \(\widetilde\alpha=\alpha/c\). Then
	\begin{enumerate}[label=(\roman*),leftmargin=3em,itemsep=0.2em]
		\item the observed joint distributions represented by \((F,G,\alpha)\) and by \((F,\widetilde G,\widetilde\alpha)\) are identical;
		\item the risk function \(R\), the ratios \(\alpha/G\), \(\dd G/G\), and the correction function \(\psi\) below are invariant under the normalization;
		\item the three integrals in Assumption~\ref{ass:regular} differ only by constant factors before and after the normalization, so their finiteness is unchanged.
	\end{enumerate}
	Henceforth we always assume that \(G\) has no mass to the right of \(b_F\), i.e.\ \(G(b_F-)=1\).
\end{lemma}

\begin{proof}
	Since the observation distribution is supported on \(\{v\leq u\}\) and \(Y<b_F\) almost surely, \(P^*\{V\geq b_F\}=0\), and the values of \(G\) to the right of \(b_F\) are irrelevant to all observations. On \(\{v\leq u<b_F\}\) we have \(\widetilde G(\dd v)=G(\dd v)/c\), hence
	\[
	\widetilde\alpha^{-1}F(\dif u)\widetilde G(\dif v)=\alpha^{-1}F(\dif u)G(\dif v),
	\]
	so the observed joint distribution is unchanged. Here \(\widetilde G/\widetilde\alpha=G/\alpha\), \(\widetilde\alpha/\widetilde G=\alpha/G\), and \(\dd\widetilde G/\widetilde G=\dd G/G\); the risk function \(R\) and the correction function \(\psi\) defined through these quantities are therefore invariant. The three integrals satisfy
	\[
	\int\frac{\dd\widetilde G}{S}=\frac1c\int\frac{\dd G}{S},\qquad
	\int\frac{F(\dif y)}{\widetilde G(y)^2}=c^2\int\frac{F(\dif y)}{G(y)^2},\qquad
	\int\frac{(y-\mu_0)^2}{\widetilde G(y)}F(\dif y)=\frac1c\int\frac{(y-\mu_0)^2}{G(y)}F(\dif y),
	\]
	so their finiteness is the same before and after the normalization. If \(b_F=+\infty\), then \(c=1\) and the normalization is trivial.
\end{proof}

Denote the empirical risk counts and the empirical risk function by
\[
K_n(s)=\sum_{i=1}^n\ind(V_i\leq s\leq U_i),\qquad R_n^0(s)=K_n(s)/n.
\]
Throughout the paper, the product-limit estimator always uses the raw empirical risk function \(R_n^0\): on samples without ties where the product-limit estimator is well defined,
\begin{align}
G_n(t)&=\prod_{i:V_i>t}\left(1-\frac{1}{K_n(V_i)}\right),\label{eq:plG}\\
F_n(y)&=1-\prod_{i:U_i\leq y}\left(1-\frac{1}{K_n(U_i)}\right).\label{eq:plF}
\end{align}
In numerical computation one may instead use the finite-sample stabilization bound \(\max\{R_n^0(s),n^{-1}+n^{-2}\}\), but the theoretical proof does not substitute this bound into \eqref{eq:plG}--\eqref{eq:plF}, so as not to destroy the identity that the product-limit masses sum to one. If the observed intervals do not form a connected sample, strictly positive weights and the uniform representation \(\halpha/G_n(U_i)\) may fail; under Assumption~\ref{ass:regular}, the probability of this failure event tends to zero (see Lemma~\ref{lem:riskpre}).

Let \(p_{ni}=F_n(\{U_i\})\) be the mass of the product-limit estimator at \(U_i\), and define
\begin{equation}
w_{ni}=np_{ni},\qquad \hmu=\sum_{i=1}^np_{ni}U_i=\frac1n\sum_{i=1}^nw_{ni}U_i.\label{eq:weights}
\end{equation}
On samples where the estimator is well defined, \(p_{ni}>0\) and \(\sum_ip_{ni}=1\), so \(n^{-1}\sum_iw_{ni}=1\). The weights also have an equivalent ratio representation. For \(t\) with \(R_n^0(t)>0\), define
\begin{equation*}
	M_n(t)=\frac{G_n(t)\{1-F_n(t-)\}}{R_n^0(t)}.\label{eq:alpha}
\end{equation*}
When \(t\) moves rightward across some \(U_i\), the factor \(1-1/K_n(U_i)\) is multiplied into \(1-F_n(t-)\), and individual \(i\) leaving the risk set multiplies \(R_n^0(t)\) by the same factor; when \(t\) moves rightward across some \(V_j\), \(G_n(t)\) is multiplied by \(K_n(V_j)/\{K_n(V_j)-1\}\), and individual \(j\) entering the risk set multiplies \(R_n^0(t)\) by its reciprocal. In both cases \(M_n(t)\) is unchanged, so \(M_n(t)\) is constant on the whole support. Taking any fixed \(t_0\) with \(R(t_0)>0\), define on the event of a positive denominator
\[
\halpha:=M_n(t_0),
\]
then \(\halpha\) does not depend on the choice of \(t_0\), and by \eqref{eq:plF} and \(p_{ni}=F_n(\{U_i\})\),
\[
w_{ni}=np_{ni}=\frac{1-F_n(U_i-)}{R_n^0(U_i)}=\frac{M_n(U_i)}{G_n(U_i)}=\frac{\halpha}{G_n(U_i)}.
\]
This is the exact sample counterpart of the population identity \(\alpha R=GS\). By the consistency of \(G_n\), \(F_n\) and \(R_n^0\), \(\halpha\to_p\alpha/G(b_F-)\); under the normalization of Lemma~\ref{lem:normalize}, \(G(b_F-)=1\) and then \(\halpha\to_p\alpha\). We prefer the mass weights \(w_{ni}=n\Delta F_n(U_i)\) below, so that the normalization identity is transparent.

For any \(\mu\), define the weighted moment function
\begin{equation}
\theta_n(\mu)=\frac1n\sum_{i=1}^nw_{ni}(U_i-\mu)=\hmu-\mu.\label{eq:theta}
\end{equation}
Since \(F^*(\dif y)=G(y)F(\dif y)/\alpha\), the population mean satisfies the observable moment condition
\[
\E^*\left\{\frac{\alpha}{G(U)}(U-\mu_0)\right\}=0.
\]

\section{Regularity conditions, influence function and asymptotic variance}
Denote
\begin{equation}
\Phi(s)=\int_{y>s}(y-\mu_0)F(\dif y).\label{eq:Phi}
\end{equation}
We use the following standard conditions.
\begin{assumption}\label{ass:regular}
The potential variables \(Y,T\) are independent and \(F,G\) are continuous; \(\alpha>0\), with \(a_G\leq a_F\) and \(R(s)>0\) on the interior of the effective observation support. We do not impose \(b_G\leq b_F\); the mass of the truncation distribution to the right of \(b_F\) is normalized away as in Lemma~\ref{lem:normalize}. Furthermore,
\begin{align}
\int\frac{G(\dif s)}{S(s)}&<\infty,\\
\int\frac{F(\dif y)}{G(y)^2}&<\infty,\\
\int\frac{(y-\mu_0)^2}{G(y)}F(\dif y)&<\infty.
\end{align}
\end{assumption}
The integral \(\int\dd G/S\) is taken over \((-\infty,b_F)\) and the other two over the support of \(F\); endpoints with vanishing denominators are understood as limits. These three are the integral conditions for invoking the central limit theorem of He (2002). The second-moment integrability of the correction term is derived in Lemma~\ref{lem:squareint}; the uniform consistency of \(F_n\) follows from the central limit theorem for the corresponding indicator functions; the sample connectedness and the well-definedness of the product-limit estimator are established independently in Lemma~\ref{lem:riskpre} before the score consistency, and are not hidden extra assumptions.

Define
\begin{equation}
m_0(u)=\frac{\alpha}{G(u)}(u-\mu_0),\qquad
\psi(u,v)=\int_v^u\frac{\Phi(s)}{R(s)^2}G^*(\dif s)-\frac{\Phi(v)}{R(v)},
\end{equation}
and let \(\xi(U,V)=m_0(U)+\psi(U,V)\). Denote
\begin{align}
\sigma_1^2&=\alpha\int\frac{(y-\mu_0)^2}{G(y)}F(\dif y),\\
\sigma_2^2&=\alpha\int\frac{\Phi(s)^2}{S(s)G(s)^2}G(\dif s),\\
\sigma_0^2&=\sigma_1^2+\sigma_2^2>0.
\end{align}

\begin{lemma}[Square-integrability of the correction term without a fourth-moment condition]\label{lem:squareint}
Let \(M_2=\int G(y)^{-2}F(\dd y)\) and \(Q=\int(y-\mu_0)^2G(y)^{-1}F(\dd y)\). If \(M_2,Q<\infty\), then \eqref{eq:squareint} holds; moreover, under \(\int S^{-1}\dd G<\infty\) from Assumption~\ref{ass:regular}, \eqref{eq:absint} also holds. That is,
\begin{align}
\int_{(-\infty,b_F)}\frac{\Phi(s)^2}{S(s)G(s)^2}G(\dd s)&<\infty,\label{eq:squareint}\\
\int_{(-\infty,b_F)}\frac{|\Phi(s)|}{S(s)G(s)^2}G(\dd s)&<\infty.\label{eq:absint}
\end{align}
\end{lemma}
\begin{proof}
Take \(a\) in the interior of the effective support with \(S(a)\geq1/2\) and \(G(a)>0\). For \(s\leq a\), since \(\int(y-\mu_0)\dd F(y)=0\), Cauchy--Schwarz gives
\[
\Phi(s)^2=\left\{\int_{y\leq s}(y-\mu_0)\dd F(y)\right\}^2
\leq QG(s)F(s),\qquad F(s)\leq M_2G(s)^2.
\]
Hence \(\Phi(s)^2/[S(s)G(s)^2]\leq2QM_2G(s)\), whose \(G\)-integral is finite. For \(s>a\),
\[
\Phi(s)^2\leq S(s)\int_{y>s}(y-\mu_0)^2\dd F(y).
\]
Using \(G(s)\geq G(a)\) and Tonelli's theorem, the required integral over the right part is at most \(G(a)^{-2}\int(y-\mu_0)^2\dd F(y)\leq G(a)^{-2}Q<\infty\).

Next we prove \eqref{eq:absint}. Let \(g(y)=y-\mu_0\). Since \(\int g\,\dd F=0\), the centering identity gives
\[
\Phi(s)=\int_{y>s}g(y)F(\dd y)=-\int_{y\le s}g(y)F(\dd y),
\qquad|\Phi(s)|\le\int_{y\le s}|g(y)|F(\dd y).
\]
By Tonelli's theorem,
\[
\int\frac{|\Phi(s)|}{S(s)G(s)^2}G(\dd s)
\le\int |g(y)|\widetilde H(y)F(\dd y),\qquad
\widetilde H(y):=\int_{s\ge y}\frac{G(\dd s)}{S(s)G(s)^2}.
\]
Still with the above \(a\), when \(y\le a\), split \(\widetilde H(y)\) at \(a\): the first segment uses \(S(s)\ge1/2\) and
\(\int_{y\le s\le a}G(\dd s)/G(s)^2=1/G(y)-1/G(a)\le1/G(y)\), the second uses \(G(s)\ge G(a)\); hence
\[
\widetilde H(y)\le\frac{2}{G(y)}
+\frac{1}{G(a)^2}\int_{s\ge a}\frac{G(\dd s)}{S(s)}
=:\frac{2}{G(y)}+C_a<\infty;
\]
when \(y>a\), we directly have \(\widetilde H(y)\le C_a\). Finally, by Cauchy--Schwarz,
\[
\int\frac{|g(y)|}{G(y)}F(\dd y)\le\sqrt{QM_2},\qquad
\int|g(y)|F(\dd y)\le\sqrt Q.
\]
Combining these yields \eqref{eq:absint}. Therefore the risk integral has not only a finite second moment, but also the absolute integrability required for the Fubini theorem below.
\end{proof}

\begin{lemma}[Compensated risk-integral identity]\label{lem:compensated}
Let \(h\) be measurable with
\[
\int |h(s)|G(s)^{-1}G(\dif s)<\infty,\qquad
\int h(s)^2G^*(\dif s)<\infty,
\]
and define
\[
\mathcal M_h(U,V)=\int_V^U h(s)\frac{G(\dif s)}{G(s)}-h(V).
\]
Then \(\E^*\{\mathcal M_h(U,V)\mid U\}=0\), and
\begin{equation}
\E^*\{\mathcal M_h(U,V)^2\}=\int h(s)^2G^*(\dif s).
\end{equation}
\end{lemma}
\begin{proof}
Given \(U=u\), the conditional distribution of \(V\) is \(G(\dif v)/G(u)\), \(v\leq u\). Fubini's theorem gives
\[
\E\left\{\int_V^u h(s)\frac{G(\dif s)}{G(s)}\,\middle|\,U=u\right\}
=\frac1{G(u)}\int_{s\leq u}h(s)G(\dif s)=\E\{h(V)\mid U=u\},
\]
and the two integrability conditions legitimize all exchanges of integration order, so the conditional mean is zero. Expanding the square and exchanging the order of integration, the diagonal term vanishes for continuous \(G\) and the two triangular regions of the double integral are equal; thus
\[
\E\left\{\left(\int_V^U h(s)\frac{G(\dif s)}{G(s)}\right)^2\right\}
=2\E\left\{h(V)\int_V^U h(s)\frac{G(\dif s)}{G(s)}\right\}.
\]
Substituting back into the expansion gives \(\E\mathcal M_h^2=\E h(V)^2=\int h^2\dd G^*\). For \(h=\Phi/R\) used in this paper, \(|h|G^{-1}\dd G=\alpha|\Phi|(SG^2)^{-1}\dd G\), so the two conclusions of Lemma~\ref{lem:squareint} guarantee precisely the absolute and square integrability here.
\end{proof}

\begin{theorem}[CLT for the weighted mean and second-moment matching]\label{thm:clt}
Under Assumption~\ref{ass:regular}, the product-limit integral central limit theorem of He (2002) gives
\begin{equation}
\sqrt n(\hmu-\mu_0)\Rightarrow N(0,\sigma_0^2).\label{eq:clt}
\end{equation}
Moreover, the \(\xi=m_0+\psi\) defined above satisfies \(\E^*\xi=0\) and \(\E^*\xi^2=\sigma_0^2\). We do not treat the concrete first-order projection remainder \(o_p(n^{-1/2})\) as an external assumption needed by the Wilks proof.
\end{theorem}
\begin{proof}
	Applying Theorem 1.1 of He (2002) with \(g(y)=y-\mu_0\) (its conditions are guaranteed by Assumption~\ref{ass:regular}) yields \eqref{eq:clt} and its two variance terms; by Lemma~\ref{lem:squareint}, the second term is finite.
	From \(F^*(\dif u)=G(u)F(\dif u)/\alpha\), direct calculation gives
	\[
	\E^*m_0(U)=\int\frac{\alpha}{G(u)}(u-\mu_0)\frac{G(u)}{\alpha}F(\dif u)=0,
	\qquad
	\E^*m_0(U)^2=\alpha\int\frac{(u-\mu_0)^2}{G(u)}F(\dif u)=\sigma_1^2.
	\]
	Let \(h(s)=\Phi(s)/R(s)\); then \(\psi=\mathcal M_h\). Lemma~\ref{lem:compensated} gives \(\E^*(\psi\mid U)=0\) and
	\[
	\E^*\psi^2=\int h(s)^2\,G^*(\dif s)
	=\int\frac{\Phi(s)^2}{R(s)^2}\frac{S(s)}{\alpha}G(\dif s)
	=\alpha\int\frac{\Phi(s)^2}{S(s)G(s)^2}G(\dif s)=\sigma_2^2,
	\]
	where we have used \(G^*(\dif s)=S(s)G(\dif s)/\alpha\) and the risk identity \(R(s)=G(s)S(s)/\alpha\) \eqref{eq:risk}; the latter merges \(R(s)^2\) with the factor \(S(s)/\alpha\) in the numerator into \(G(s)^2S(s)/\alpha\).
	Hence \(m_0(U)\) and \(\psi(U,V)\) are uncorrelated and
	\(\E^*\xi^2=\sigma_1^2+\sigma_2^2=\sigma_0^2\).
	The sign correspondence with the product-limit risk-projection expression has been verified on a fixed interval in Lemma~\ref{lem:projection} of the appendix; the final step of the main theorem does not require the random projection remainder on the whole support.
\end{proof}

\section{NEL and IFEL}
\subsection{Naive plug-in empirical likelihood}
For \(\mu\), define \(\widehat m_i(\mu)=w_{ni}(U_i-\mu)\). The naive plug-in empirical likelihood ratio is
\begin{equation}
R_N(\mu)=\sup\left\{\prod_{i=1}^n(np_i):p_i\geq0,\ \sum_ip_i=1,\ \sum_ip_i\widehat m_i(\mu)=0\right\}.\label{eq:nelratio}
\end{equation}
Denote \(\ell_N(\mu)=-2\log R_N(\mu)\), with \(\ell_N(\mu)=+\infty\) when the zero point is not in the convex hull of the auxiliary vector.

\begin{theorem}[Weighted chi-square limit of the NEL]\label{thm:nel}
Under Assumption~\ref{ass:regular}, if \(\sigma_1^2>0\), then
\[
\ell_N(\mu_0)\Rightarrow\omega\chi_1^2,\qquad
\omega=\frac{\sigma_0^2}{\sigma_1^2}=1+\frac{\sigma_2^2}{\sigma_1^2}\geq1.
\]
When \(\sigma_2^2>0\), the NEL interval using the standard \(\chi_1^2\) critical value is asymptotically undercovering.
\end{theorem}
\begin{proof}
By Lemma~\ref{lem:scoreL2} below,
\[
\frac1n\sum_i\widehat m_i(\mu_0)^2\to_p\sigma_1^2,\qquad
\max_i|\widehat m_i(\mu_0)|=o_p(\sqrt n).
\]
Also \(n^{-1}\sum_i\widehat m_i(\mu_0)=\hmu-\mu_0\). By Theorem~\ref{thm:clt}, multiplied by \(\sqrt n\) it converges to \(N(0,\sigma_0^2)\). The standard one-dimensional Taylor expansion of empirical likelihood then gives
\[
\ell_N(\mu_0)=\frac{n(\hmu-\mu_0)^2}{\sigma_1^2}+o_p(1),
\]
and the conclusion follows from the continuous mapping theorem.
\end{proof}

\begin{corollary}[Naive empirical likelihood with variance-ratio calibration (cNEL)]\label{cor:cnel}
Under Assumption~\ref{ass:regular}, suppose \(\sigma_1^2>0\), and on samples where the product-limit estimator is well defined take
\[
b_{ni}=w_{ni}(U_i-\hmu),\qquad
\widehat\sigma_{1,n}^2=\Pn b_{ni}^2,\qquad
\widehat\sigma_{0,n}^2=\Pn(b_{ni}+\widehat\psi_i)^2,\qquad
\homega=\frac{\widehat\sigma_{0,n}^2}{\widehat\sigma_{1,n}^2}.
\]
Here \(\widehat\psi_i\) is defined in \eqref{eq:psihat} of the next subsection and does not depend on the parameter \(\mu\) under test. Define the calibrated statistic \(\ell_{\mathrm{cNEL}}(\mu)=\ell_N(\mu)/\homega\). Then
\[
\homega\xrightarrow{p}\omega=\sigma_0^2/\sigma_1^2,\qquad
\ell_{\mathrm{cNEL}}(\mu_0)\Rightarrow\chi_1^2.
\]
\end{corollary}
\begin{proof}
By Lemma~\ref{lem:scoreL2}, \(\Pn b_{ni}^2\to_p\sigma_1^2\). Lemma~\ref{lem:plugin}, \(\hmu-\mu_0=o_p(1)\) and \(\Pn w_{ni}^2=O_p(1)\) guarantee \(\Pn(b_{ni}+\widehat\psi_i)^2-\Pn\widehat\eta_i(\mu_0)^2=o_p(1)\), so the numerator converges to \(\sigma_0^2\). The conclusion then follows from Theorem~\ref{thm:nel} and Slutsky's theorem.
\end{proof}

\subsection{Influence-function empirical likelihood}
Define the centered tail estimate
\begin{equation}
\widehat\Phi^c(s)=\frac1n\sum_{j:U_j>s}w_{nj}(U_j-\hmu).\label{eq:phihat}
\end{equation}
Since \(\sum_iw_{ni}=n\), this coincides exactly with the original definition
\[
\widehat\Phi_\mu^c(s)=\frac1n\sum_{j:U_j>s}w_{nj}\{(U_j-\mu)-\theta_n(\mu)\}
\]
and therefore does not depend on \(\mu\). With \(R_n^0(s)=K_n(s)/n\), define
\begin{equation}
\widehat\psi_i=\frac1n\sum_{j:V_i\leq V_j\leq U_i}
\frac{\widehat\Phi^c(V_j)}{R_n^0(V_j)^2}-\frac{\widehat\Phi^c(V_i)}{R_n^0(V_i)},
\qquad \widehat\eta_i(\mu)=w_{ni}(U_i-\mu)+\widehat\psi_i.
\label{eq:psihat}
\end{equation}

\begin{lemma}[Exact centering]\label{lem:centering}
For samples without ties where the product-limit estimator is well defined,
\begin{equation}
\sum_{i=1}^n\widehat\psi_i=0,\qquad
\frac1n\sum_{i=1}^n\widehat\eta_i(\mu)=\hmu-\mu.
\end{equation}
\end{lemma}
\begin{proof}
Exchange the order of the finite sums in the first term, and use the correct column-counting identity
\[
\sum_{i=1}^n\ind(V_i\leq V_j\leq U_i)=K_n(V_j)=nR_n^0(V_j).
\]
Then
\[
\sum_i\frac1n\sum_{j:V_i\leq V_j\leq U_i}\frac{\widehat\Phi^c(V_j)}{R_n^0(V_j)^2}
=\sum_j\frac{\widehat\Phi^c(V_j)}{R_n^0(V_j)},
\]
which cancels the second term exactly. Using \(n^{-1}\sum_iw_{ni}=1\) gives the second identity.
\end{proof}

\section{Direct plug-in consistency and tail control}
Let \(b_{ni}=w_{ni}(U_i-\hmu)\). Then \(\sum_ib_{ni}=0\), and
\begin{equation}
\widehat\Phi^c(s)=\frac1n\sum_{U_i>s}b_{ni}=-\frac1n\sum_{U_i\leq s}b_{ni}.\label{eq:phicum}
\end{equation}
This section proves \(n^{-1}\sum_i\{\widehat\eta_i(\mu_0)-\xi_i\}^2\to_p0\). The proof proceeds along three independent technical routes: Lemma~\ref{lem:riskpre} establishes a high-probability well-definedness event for the product-limit estimator without relying on the weighted-score consistency; Lemma~\ref{lem:scoreL2} controls the empirical \(L^2\) error of the weighted moment term; Lemmas~\ref{lem:lefttail} and~\ref{lem:righttail} control the left and right tails of the empirical correction term by a discrete Hardy inequality and a Schur operator bound, respectively; Lemma~\ref{lem:compact} handles the fixed compact interval; the final Lemma~\ref{lem:plugin} merges the three parts.

\begin{lemma}[Preliminary risk-set event and well-definedness of the product-limit estimator without relying on the weighted score]\label{lem:riskpre}
For fixed cut points \(a<b\) in the interior of the effective support, with \(F(a)\leq1/2\) and \(G(b)>0\), let \(c_a=S(a)/2\) and \(c_b=G(b)/2\). Under Assumption~\ref{ass:regular}, there exists an event \(\mathcal E_n(a,b)\) with \(\Prob\{\mathcal E_n(a,b)\}\to1\), on which:
\begin{align*}
K_n(V_{(j)})&\geq c_aj &&(V_{(j)}\leq a),\\
K_n(V_i)&\geq c_bL_n(V_i) &&(V_i>b),\\
K_n(V_{(1)})&=1,\qquad K_n(V_{(j)})\geq2 &&(2\leq j\leq n).
\end{align*}
Consequently the union of the observed intervals is connected, \(F_n\) has positive mass at every observed response point, \(\sum_i\Delta F_n(U_i)=1\) and \(G_n(U_i)>0\); the ordinary Lynden--Bell product-limit weights are positive and sum to \(n\). The probabilistic conclusions of this lemma do not use the weighted-score consistency, the Hardy--Schur operator tail smallness, or the IFEL main theorem.
\end{lemma}
\begin{proof}
The complete probabilistic arguments for the left-tail lower bound \(K_n(V_{(j)})\geq c_aj\) and the right-tail lower bound \(K_n(V_i)\geq c_bL_n(V_i)\) are given in the first halves of the proofs of Lemmas~\ref{lem:lefttail} and~\ref{lem:righttail}, respectively: the former conditions on all \(V_i\) and the latter on all \(U_i\); both use only Chernoff bounds for binomial random variables and deterministic tail ratios, do not rely on the weighted-score consistency, and do not rely on this lemma, so the citations here create no circularity.

Take the intersection of three events---the left tail, the fixed \([a,b]\), and the right tail---as \(\mathcal E_n(a,b)\); all three probabilities tend to one, so \(\Prob\{\mathcal E_n(a,b)\}\to1\), and we argue on this intersection. On the fixed \([a,b]\), \(\inf R>0\), and \(R_n^0=G_n^*-F_n^*(\cdot-)\) satisfies \(\|R_n^0-R\|_\infty=o_p(1)\) by the uniform law of large numbers for two ordinary empirical distribution functions; hence \(K_n(V_{(j)})\geq2\) with probability tending to one in this region. To check the remaining locations, fix in advance an integer \(J\geq2/c_a\). In the left region, \(K_n(V_{(j)})=j\geq2\) already holds for \(j<J\) with \(j\geq2\), while \(K_n(V_{(j)})\geq c_aj\geq2\) for \(j\geq J\); on the right, for \(V_{(j)}>b\), by monotonicity of \(L_n\) and \(V_{(j)}\leq\max_iV_i\),
\[
L_n(V_{(j)})\geq L_n(\max_iV_i)\to_p\infty,
\qquad
K_n(V_{(j)})\geq c_bL_n(V_{(j)})\geq2
\]
with probability tending to one.

Thus, with high probability, \(K_n(V_{(j)})\geq2\) for every \(j\geq2\); apart from individual \(j\) itself, the count contains at least one \(i<j\) with \(U_i\geq V_{(j)}\), so the intervals \([V_i,U_i]\) and \([V_{(j)},U_{(j)}]\) overlap at \(V_{(j)}\), and the union of all intervals is connected; continuous distributions exclude ties at the endpoints. On the other hand, by connectedness of the union, when the responses are arranged in ascending order, the risk count at every non-maximal \(U\) is at least 2, while at the maximal \(U\) it is 1. Positivity of the weights, total mass one and \(G_n(U_i)>0\) follow from the two product-limit formulas. The entire derivation only invokes the conditional distributions of the model, ordinary empirical-process laws of large numbers, and deterministic tail ratios.
\end{proof}

\begin{lemma}[Empirical \(L^2\) consistency of the weighted score]\label{lem:scoreL2}
Under Assumption~\ref{ass:regular}, let \(m_0(u)=\alpha(u-\mu_0)/G(u)\). Then
\begin{align}
\frac1n\sum_i\{w_{ni}(U_i-\mu_0)-m_0(U_i)\}^2&=o_p(1),\label{eq:scoreL2}\\
\frac1n\sum_i(b_{ni}-m_0(U_i))^2&=o_p(1),\qquad
\frac1n\sum_iw_{ni}^2=O_p(1).\label{eq:scorecenter}
\end{align}
\end{lemma}
\begin{proof}
We first work on the high-probability event of Lemma~\ref{lem:riskpre}, so all empirical weights are strictly positive, sum to \(n\), and the product-limit identities are valid; the estimator may be extended arbitrarily on the complement of this event without affecting the probability limits below. From \(F^*(\dif u)=G(u)F(\dif u)/\alpha\) and \(M_2=\int G(u)^{-2}F(\dif u)<\infty\),
\[
P^*\{G(U)\leq t\}=\frac1\alpha\int_{G(u)\leq t}G(u)F(\dif u)
\leq\frac{t}{\alpha}\int_{G(u)\leq t}F(\dif u)
\leq\frac{M_2}{\alpha}t^3,
\]
where the second inequality follows from \(\int_{G(u)\leq t}F(\dif u)\leq t^2\int_{G(u)\leq t}G(u)^{-2}F(\dif u)\leq M_2t^2\) (on \(\{G(u)\leq t\}\), \(1\leq t^2G(u)^{-2}\)).
Take \(1/3<\gamma<1/2\); the union bound gives \(\Prob\{\min_iG(U_i)<n^{-\gamma}\}\leq(M_2/\alpha)n^{1-3\gamma}\to0\). Fix \(b\) with \(S(b)>0\) and \(G(b)>0\). Since \(R_n^0=G_n^*-F_n^*(\cdot-)\), the uniform error of ordinary empirical distribution functions is \(O_p(n^{-1/2})\). On the above high-probability event, for all \(U_i\leq b\),
\[
R(U_i)\geq\frac{S(b)}{\alpha}n^{-\gamma},\qquad
\sup_{i:U_i\leq b}\left|\frac{R_n^0(U_i)}{R(U_i)}-1\right|=o_p(1).
\]
Also, by the product-limit mass identity \(w_{ni}=\{1-F_n(U_i-)\}/R_n^0(U_i)\) and \(\alpha/G(u)=S(u)/R(u)\) (write \(m_w(u)=\alpha/G(u)\)), we decompose the ratio explicitly on \(U_i\leq b\) as
\[
\frac{w_{ni}}{\alpha/G(U_i)}
=\frac{1-F_n(U_i-)}{S(U_i)}\cdot\frac{R(U_i)}{R_n^0(U_i)}.
\]
The difference of the first factor from 1 is uniformly controlled by \(\|F_n-F\|_\infty/S(b)\) (using \(S(U_i)\geq S(b)\)), and the second factor converges to 1 uniformly by \(\sup_{i:U_i\leq b}|R_n^0(U_i)/R(U_i)-1|=o_p(1)\), where \(\|F_n-F\|_\infty=o_p(1)\) follows from applying the theorem of He to fixed indicator functions plus a finite-grid argument. Hence
\[
\sup_{U_i\leq b}\left|\frac{w_{ni}}{\alpha/G(U_i)}-1\right|=o_p(1).
\] The weighted squared error over this region is therefore \(o_p(1)\), because \(\E^*m_0(U)^2=\sigma_1^2<\infty\).

For \(U_i>b\), take a fixed \(b_0<b\) with \(G(b_0)>0\). On the high-probability event of Lemma~\ref{lem:riskpre}, \(w_{ni}=\halpha/G_n(U_i)\), and monotonicity of \(G_n\) gives \(G_n(U_i)\geq G_n(b_0)\); from \(\halpha\to_p\alpha/G(b_F-)\) and \(G_n(b_0)\to_pG(b_0)>0\),
\[
w_{ni}\leq\frac{\halpha}{G_n(b_0)}=O_p(1),
\qquad
m_w(U_i)=\frac{\alpha}{G(U_i)}\leq\frac{\alpha}{G(b_0)}.
\]
Thus the right-tail error is controlled by \(O_p(1)\Pn[(U_i-\mu_0)^2\ind(U_i>b)]\). Letting first \(n\to\infty\) and then \(b\uparrow b_F\), this term vanishes by \(\E^*U^2<\infty\); the latter follows from \(\sigma_1^2<\infty\) and \(G\leq1\), since
\[
\int(y-\mu_0)^2F(\dif y)\leq\int\frac{(y-\mu_0)^2}{G(y)}F(\dif y)<\infty.
\]
This gives \eqref{eq:scoreL2}. With the same partition and the factor \((U_i-\mu_0)^2\) dropped, we get \(\Pn w_{ni}^2=O_p(1)\). Finally, \(\hmu-\mu_0=o_p(1)\), and
\[
b_{ni}-m_0(U_i)=\{w_{ni}(U_i-\mu_0)-m_0(U_i)\}-w_{ni}(\hmu-\mu_0),
\]
which yields \eqref{eq:scorecenter}.
\end{proof}

\begin{lemma}[Left-tail risk set and the Hardy bound]\label{lem:lefttail}
Fix \(a\) with \(F(a)\leq1/2\). Let \(V_{(1)}<\cdots<V_{(n)}\) and \(K_{(j)}=K_n(V_{(j)})\). Then
\[
\Prob\{K_{(j)}\geq c_aj\text{ for all }V_{(j)}\leq a\}\to1,
\qquad c_a=S(a)/2\geq1/4.
\]
On this event, let \(\widehat\psi_i^{\leq a}\) be the part of \eqref{eq:psihat} keeping only the integral terms with \(V_j\leq a\), and keeping the endpoint term only when \(V_i\leq a\). Then
\begin{equation}
\frac1n\sum_i(\widehat\psi_i^{\leq a})^2
\leq\frac{4(1+2/c_a)^2}{c_a^2}\frac1n\sum_{i:V_i\leq a}b_{ni}^2.
\label{eq:leftHardy}
\end{equation}
Consequently, for every \(\varepsilon>0\),
\[
\lim_{a\downarrow a_G}\limsup_n\Prob\{\Pn(\widehat\psi^{\leq a})^2>\varepsilon\}=0.
\]
\end{lemma}
\begin{proof}
Given \(V_1,\ldots,V_n\), the \(U_i\) are conditionally independent; if \(V_i\leq s\leq a\), then
\[
\Prob(U_i\geq s\mid V_i)=\frac{S(s)}{S(V_i)}\geq S(a).
\]
Hence for \(V_{(j)}\leq a\), the risk count \(K_{(j)}\) is stochastically bounded below by a binomial variable with parameters \(j\) and success probability \(S(a)\). The Chernoff bound gives \(\Prob(K_{(j)}<c_aj)\leq e^{-S(a)j/8}\). Summing over \(j\geq J\), the bound vanishes as \(J\to\infty\). For the fixed first \(J\) order statistics, \(V_{(J)}\to a_G\) and \(F(V_{(J)})\to0\), so with probability tending to one the first \(J\) intervals all cover \(V_{(J)}\), and then \(K_{(j)}=j\) for \(j\leq J\); in particular, \(K_{(j)}\geq c_aj\) holds automatically for \(j\leq J\) (since \(c_a\leq1/2<1\)). The risk-set lower bound follows.

Let \(q_j=\widehat\Phi^c(V_{(j)})/R_n^0(V_{(j)})\). By \eqref{eq:phicum},
\[
q_j=-\frac{\sum_{U_i\leq V_{(j)}}b_{ni}}{K_{(j)}},\qquad
|q_j|\leq\frac1{c_aj}\sum_{k\leq j}|b_{n,[k]}|,
\]
where \(b_{n,[k]}\) is arranged in ascending order of \(V\); here we use \(U_i\leq V_{(j)}\Rightarrow V_i\leq V_{(j)}\). The discrete Hardy inequality gives \(\|q\|_2\leq2c_a^{-1}\|b\ind(V\leq a)\|_2\). Let \(J_a=\#\{i:V_i\leq a\}\). For \(V_i=V_{(r)}\leq a\), the absolute value of the integral term is at most \(c_a^{-1}\sum_{j=r}^{J_a}|q_j|/j\); the \(\ell^2\) norm of the transposed Hardy operator is likewise at most 2. Adding the endpoint term \(|q_r|\) gives
\[
\|\widehat\psi^{\leq a}\|_2\leq(1+2/c_a)\|q\|_2,
\]
i.e.\ \eqref{eq:leftHardy}. Finally, by Lemma~\ref{lem:scoreL2}, \(\Pn[b_{ni}^2\ind(V_i\leq a)]\) is controlled by
\[
2\Pn(b_{ni}-m_0(U_i))^2+2\Pn[m_0(U_i)^2\ind(V_i\leq a)].
\]
The first term vanishes as \(n\to\infty\); the second vanishes as \(a\downarrow a_G\) by \(\E^*m_0(U)^2<\infty\) and the dominated convergence theorem. Therefore, first fixing \(a\) and letting \(n\to\infty\), and then letting \(a\downarrow a_G\), we obtain the limiting expression in the statement.
\end{proof}

\begin{lemma}[Right-tail risk set and the Schur bound]\label{lem:righttail}
Fix \(b\) with \(G(b)>0\), and let \(L_n(s)=\#\{i:U_i>s\}\). Under Assumption~\ref{ass:regular},
\[
\Prob\{K_n(V_j)\geq c_bL_n(V_j)\text{ for all }V_j>b\}\to1,
\qquad c_b=G(b)/2.
\]
Moreover, on this event, let \(\widehat\psi_i^{>b}\) be the part of \eqref{eq:psihat} keeping only the integral terms with \(V_j>b\) and the endpoint term when \(V_i>b\); then
\begin{equation}
\frac1n\sum_i(\widehat\psi_i^{>b})^2
\leq D(c_b)\frac1n\sum_{U_i>b}b_{ni}^2,
\qquad D(c)=\left\{\frac{\sqrt8}{c}\left(1+\frac{\sqrt8}{c}\right)\right\}^2.
\label{eq:rightSchur}
\end{equation}
At the same time \(L_n(\max_iV_i)\to_p\infty\), and therefore
\[
\lim_{b\uparrow b_F}\limsup_n\Prob\{\Pn(\widehat\psi^{>b})^2>\varepsilon\}=0.
\]
\end{lemma}
\begin{proof}
Given all response observations \(U_1,\ldots,U_n\), the truncation variables \(V_i\) are conditionally independent with
\[
\Prob(V_i\leq s\mid U_i=u)=\frac{G(s)}{G(u)},\qquad s\leq u.
\]
We first establish a uniform risk-set lower bound that does not condition on the ordering of the \(V\)'s. Let \(U_{[1]}>\cdots>U_{[n]}\) be the responses in descending order. For each \(k\in\{1,\ldots,n-1\}\), consider the order interval \(U_{[k+1]}<s<U_{[k]}\), on which \(L_n(s)=k\). To handle the case where this interval straddles the threshold \(b\), define the deterministic (given \(U\)) comparison points
\[
\tau_{n,k}=\max\{b,U_{[k+1]}\}\quad(<U_{[k]}),\qquad
Z_{n,k}=\sum_{i=1}^k\ind\{V_{[i]}^{(U)}\leq\tau_{n,k}\}.
\]
Here \(V_{[i]}^{(U)}\) is paired with \(U_{[i]}\). For any \(s>b\) in this interval, \(s>\tau_{n,k}\), and the first \(k\) responses are all greater than \(s\); hence \(K_n(s)\geq Z_{n,k}\) simultaneously for all such \(s\). Given all response observations, \(Z_{n,k}\) is the sum of \(k\) independent Bernoulli random variables with
\[
\Prob\{V_{[i]}^{(U)}\leq\tau_{n,k}\mid U\}
=\frac{G(\tau_{n,k})}{G(U_{[i]})}\geq G(b),\qquad i\leq k.
\]
Therefore, with \(c_b=G(b)/2\), the Chernoff inequality gives
\[
\Prob(Z_{n,k}<c_bk\mid U_1,\ldots,U_n)\leq\exp\{-G(b)k/8\}.
\]
If \(s>b\) and \(s<U_{[n]}\), then \(L_n(s)=n\); taking \(\tau_{n,n}=b\) gives the corresponding \(n\)-term Bernoulli lower bound. Note that the union bound above is effective only for \(k\) such that the interval \((U_{[k+1]},U_{[k]})\) intersects \(\{s>b\}\), i.e.\ \(U_{[k]}>b\); for the remaining \(k\) the corresponding set of \(s\) is empty and can be ignored. At the endpoint \(s=U_{[k]}\) the risk count is no smaller than the risk count immediately to its right, so the endpoint case is covered by the lower bound for the right-side interval. Summing the bound over all thresholds with \(s>b\) and \(L_n(s)\geq M\) gives
\begin{equation}
\Prob\{\exists s>b:L_n(s)\geq M,\ K_n(s)<c_bL_n(s)\}
\leq\sum_{k=M}^ne^{-G(b)k/8}
\leq\frac{e^{-G(b)M/8}}{1-e^{-G(b)/8}}.
\label{eq:rightChernoff}
\end{equation}
This sum runs over adjacent order intervals of \(U\), so there is no issue of misapplying conditional independence to events indexed by the ordering of \(V\).

Next we prove \(L_n(\max_iV_i)\to_p\infty\). Let \(u_*(t)=\Prob^*(U>t)\) and \(v_*(t)=\Prob^*(V>t)\); then
\begin{align*}
u_*(t)&=\alpha^{-1}\int_{y>t}G(y)F(\dif y)\geq\alpha^{-1}G(t)S(t),\\
v_*(t)&=\alpha^{-1}\int_{s>t}S(s)G(\dif s)\leq\alpha^{-1}S(t)\{1-G(t)\}.
\end{align*}
If \(b_G\geq b_F\), we further have the sharper bound for \(t<b_F\):
\[
v_*(t)\leq\alpha^{-1}S(t)\{G(b_F-)-G(t)\},\qquad
\frac{v_*(t)}{u_*(t)}\leq\frac{G(b_F-)-G(t)}{G(t)}\to0.
\]
with \(t\uparrow b_F\); when \(b_G<b_F\), it suffices to fix a threshold between the two endpoints. When the two endpoints coincide (including the case \(b_G>b_F\) after the normalization of Lemma~\ref{lem:normalize}), the tail ratio above together with the continuity of the observed marginal distributions allows a direct application of Lemma~\ref{lem:diagonal} of the appendix to choose deterministic \(t_n\) with \(nu_*(t_n)\to\infty\) and \(nv_*(t_n)\to0\). Then \(\Prob(\max_iV_i>t_n)\leq nv_*(t_n)\to0\); meanwhile, on the event \(\{\max_iV_i\leq t_n\}\), by monotonicity of \(L_n\),
\[
L_n(\max_iV_i)\geq L_n(t_n)=\#\{i:U_i>t_n\}\to_p\infty
\]
(binomial concentration). The probability of this event tends to one, so \(L_n(\max_iV_i)\to_p\infty\).

For any fixed \(M\), on the event \(L_n(\max_iV_i)\geq M\), every point with \(V_j>b\) has \(L_n(V_j)\geq M\). Combining this with \eqref{eq:rightChernoff} gives
\[
\limsup_n\Prob\{\exists j:V_j>b,\ K_n(V_j)<c_bL_n(V_j)\}
\leq\frac{e^{-G(b)M/8}}{1-e^{-G(b)/8}}.
\]
Finally, letting \(M\to\infty\) yields the relative risk-set lower bound for the right tail. The Schur bound needed in the next paragraph is a deterministic result and is completely independent of this conditional-probability argument.

For the deterministic operator bound, let \(V_{[j]}\) be arranged in descending order, and write \(L_j=L_n(V_{[j]})\) and \(K_j=K_n(V_{[j]})\). The matrix below keeps only rows with \(V_{[j]}>b\), so \(L_j\geq1\) on the above high-probability event. By \eqref{eq:phicum},
\[
q_j:=\frac{\widehat\Phi^c(V_{[j]})}{R_n^0(V_{[j]})}
=\sum_{k\leq L_j}\frac{b_{n,[k]}^{(U)}}{K_j},
\]
where \(b_{n,[k]}^{(U)}\) is arranged in descending order of \(U\); since \(V_{[j]}>b\), all \(k\leq L_j\) satisfy \(U_{[k]}>V_{[j]}>b\), so the zeroing previously applied at \(U_{[k]}\leq b\) takes effect automatically on these rows. The matrix \(A_{jk}=\ind(k\leq L_j)/K_j\) is dominated entrywise by \(H_{jk}=\ind(k\leq L_j)/(cL_j)\). We first verify \(L_j\geq j\): for \(i\leq j\) we have \(V_{[i]}\geq V_{[j]}\), hence \(U_{[i]}\geq V_{[i]}\geq V_{[j]}\), and \(U_{[i]}>V_{[j]}\) for continuous distributions, i.e.\ the first \(j\) responses all enter \(L_j\). With Schur weights \(r_j=j^{-1/2}\) and \(s_k=k^{-1/2}\): the first condition follows from \(\sum_{k\leq L_j}k^{-1/2}\leq2\sqrt{L_j}\) and \(L_j\geq j\),
\[
\sup_j\frac1{r_j}\sum_kH_{jk}s_k\leq\frac2c;
\]
the second condition is verified piecewise: for \(j<k\) with \(L_j\geq k\) use \(1/L_j\leq1/k\), for \(j\geq k\) use \(1/L_j\leq1/j\); hence
\[
\sum_{j:L_j\geq k}\frac{j^{-1/2}}{L_j}
\leq\frac1k\sum_{j<k}j^{-1/2}+\sum_{j\geq k}j^{-3/2}
\leq\frac{2}{\sqrt k}+\frac{2}{\sqrt k}=\frac4{\sqrt k},
\]
and multiplying by \(1/s_k=\sqrt k\) and then by \(1/c\) gives
\[
\sup_k\frac1{s_k}\sum_jH_{jk}r_j\leq\frac4c.
\]
Thus \(\|A\|_{2\to2}\leq\sqrt8/c\). The matrix \(B\) corresponding to the integral term satisfies \(0\leq B_{kj}\leq A_{jk}\), so \(\|B\|_{2\to2}\leq\sqrt8/c\). The Euclidean norm of the endpoint term is at most \(\|q\|_2\), which yields \eqref{eq:rightSchur}.

As \(b\uparrow b_F\), \(G(b)\to G(b_F-)>0\), so \(D(c_b)\) is uniformly bounded (under the effective normalization of Lemma~\ref{lem:normalize} this limit is 1). By Lemma~\ref{lem:scoreL2},
\[
\Pn[b_{ni}^2\ind(U_i>b)]
\leq2\Pn(b_{ni}-m_0(U_i))^2+2\Pn[m_0(U_i)^2\ind(U_i>b)].
\]
The first term tends to zero, and the second tends to zero by \(\E^*m_0(U)^2<\infty\) and dominated convergence, which completes the proof.
\end{proof}

\begin{lemma}[Empirical integral consistency on a fixed compact interval]\label{lem:compact}
Fix \(a<b\) such that \([a,b]\) lies in the interior of the effective support. Let \(\widehat\psi_i^{(a,b]}\) be the part of \eqref{eq:psihat} with the integration variable restricted to \((a,b]\) and the endpoint term kept only when \(V_i\in(a,b]\); define \(\psi_i^{(a,b]}\) with the same restrictions. Then
\[
\max_{1\leq i\leq n}|\widehat\psi_i^{(a,b]}-\psi_i^{(a,b]}|\to_p0.
\]
\end{lemma}
\begin{proof}
Write \(m_i=m_0(U_i)\). From \(\widehat\Phi^c(s)=\Pn[b_{ni}\ind(U_i>s)]\) and \(\Phi(s)=\E^*[m_0(U)\ind(U>s)]\),
\begin{align*}
\sup_s|\widehat\Phi^c(s)-\Phi(s)|
&\leq\{\Pn(b_{ni}-m_i)^2\}^{1/2}\\
&\quad+\sup_s|\Pn[m_i\ind(U_i>s)]-\E^*[m_0(U)\ind(U>s)]|=o_p(1).
\end{align*}
The last supremum vanishes by the uniform law of large numbers over the half-line VC class, whose integrable envelope \(|m_0(U)|\) satisfies \(\E^*|m_0(U)|<\infty\) (which follows from \(\E^*m_0(U)^2=\sigma_1^2<\infty\)). Let \(f_n(s)=\widehat\Phi^c(s)/R_n^0(s)^2\) and \(f(s)=\Phi(s)/R(s)^2\), considered on the fixed \([a,b]\). Since \(\inf_{[a,b]}R>0\) and \(\|R_n^0-R\|_\infty=o_p(1)\), we have \(\|f_n-f\|_{\infty,[a,b]}=o_p(1)\). The function \(f\) has bounded variation on the fixed interval: \(\TV_{[a,b]}(\Phi)\leq\int|y-\mu_0|F(\dif y)\leq\sqrt{Q}<\infty\) (by Cauchy--Schwarz from the integrability of \((y-\mu_0)^2/G(y)\) with respect to \(F\) and \(G\leq1\)); \(G\) and \(S\) are monotone and bounded, and \(R=GS/\alpha\) stays away from zero on \([a,b]\); hence \(\Phi/R^2\) is of bounded variation. Writing \(H_n=G_n^*-G^*\), Stieltjes integration by parts gives, for all \([x,y]\subset[a,b]\),
\[
\left|\int_{[x,y]}f\dd H_n\right|
\leq\{\TV_{[a,b]}(f)+4\|f\|_{\infty,[a,b]}\}\|H_n\|_\infty.
\]
For the empirical integral of \(f_n-f\), since \(G_n^*\) is a probability measure, the absolute value is at most \(\|f_n-f\|_{\infty,[a,b]}\). Therefore
\[
\begin{aligned}
&\sup_{[x,y]\subset[a,b]}\left|\int_{[x,y]}f_n\dd G_n^*-\int_{[x,y]}f\dd G^*\right|\\
&\quad\leq\|f_n-f\|_{\infty,[a,b]}
+\{\TV(f)+4\|f\|_\infty\}\|G_n^*-G^*\|_\infty=o_p(1).
\end{aligned}
\]
The supremum above includes the intersections of the random sample endpoints \([V_i,U_i]\) with \([a,b]\). The endpoint term also converges uniformly by \(\widehat\Phi^c/R_n^0\to_p\Phi/R\) on \([a,b]\). The conclusion follows.
\end{proof}

\begin{lemma}[Direct plug-in consistency of the IFEL auxiliary vector]\label{lem:plugin}
Under Assumption~\ref{ass:regular},
\begin{equation}
\frac1n\sum_{i=1}^n\{\widehat\eta_i(\mu_0)-\xi(U_i,V_i)\}^2=o_p(1).
\label{eq:plugin}
\end{equation}
Consequently,
\begin{equation}
\max_i|\widehat\eta_i(\mu_0)|=o_p(\sqrt n),\qquad
\frac1n\sum_i\widehat\eta_i(\mu_0)^2\to_p\sigma_0^2.
\end{equation}
\end{lemma}
\begin{proof}
The proof is divided into five steps: the first step controls the weighted moment term; the second step writes a three-part decomposition of the same rule and an explicit error budget; the third step controls the five terms of the budget one by one; the fourth step first fixes \(a,b\) and then lets \(n\to\infty\) to merge the limits; the fifth step derives the maximum-term and sample second-moment conclusions.

\textbf{Step 1 (weighted moment term).} By Lemma~\ref{lem:scoreL2},
\(\Pn\{w_{ni}(U_i-\mu_0)-m_0(U_i)\}^2=o_p(1)\).

\textbf{Step 2 (three-part decomposition and error budget).} Fix \(a<b\), and split both \(\widehat\psi_i\) and \(\psi_i\) into three parts by the same rule: the integral terms are split according to the position of the integration variable into \(s\leq a\), \(a<s\leq b\), \(s>b\), and the endpoint term is kept or dropped according to the position of \(V_i\). Specifically, \(\widehat\psi^{\leq a}\) keeps the integral terms with \(V_j\leq a\) and the endpoint term only when \(V_i\leq a\); the integral term requires \(V_i\leq V_j\), so \(V_j\leq a\) implies \(V_i\leq a\), and it is nonzero only for individuals with \(V_i\leq a\). \(\widehat\psi^{>b}\) keeps the integral terms with \(V_j>b\) and the endpoint term when \(V_i>b\), where the integral term may be carried by individuals with \(V_i\leq b\) through contributions with \(s>b\). The remaining part is denoted by \(\widehat\psi^{(a,b]}\). The quantities \(\psi^{\leq a}\), \(\psi^{(a,b]}\), \(\psi^{>b}\) are defined by the same rule. Summing over individuals gives
\[
\widehat\psi_i=\widehat\psi_i^{\leq a}+\widehat\psi_i^{(a,b]}+\widehat\psi_i^{>b},
\qquad
\psi_i=\psi_i^{\leq a}+\psi_i^{(a,b]}+\psi_i^{>b},\qquad i=1,\ldots,n.
\]
Write \(\|z\|_{n,2}^2=n^{-1}\sum_iz_i^2\) for the empirical norm. The triangle inequality for \(\widehat\psi-\psi\), with \(\|\widehat\psi^{\leq a}-\psi^{\leq a}\|_{n,2}\leq\|\widehat\psi^{\leq a}\|_{n,2}+\|\psi^{\leq a}\|_{n,2}\) (and similarly for the \(>b\) part) substituted in, yields the explicit error budget
\begin{equation}
\begin{aligned}
\|\widehat\psi-\psi\|_{n,2}
&\leq\|\widehat\psi^{\leq a}\|_{n,2}+\|\widehat\psi^{>b}\|_{n,2}
+\max_i|\widehat\psi_i^{(a,b]}-\psi_i^{(a,b]}|\\
&\quad+\|\psi^{\leq a}\|_{n,2}+\|\psi^{>b}\|_{n,2}.
\end{aligned}
\label{eq:budget}
\end{equation}

\textbf{Step 3 (term-by-term control of the five budget terms).}
\begin{enumerate}[label=(\roman*),leftmargin=3em,itemsep=0.2em]
\item Left-tail empirical term. Lemma~\ref{lem:lefttail} gives \(\|\widehat\psi^{\leq a}\|_{n,2}\leq\sqrt{C_a}\,\|b\ind(V\leq a)\|_{n,2}\), where \(C_a=4(1+2/c_a)^2/c_a^2\) and \(c_a=S(a)/2\). Taking \(F(a)\leq1/2\) gives \(c_a\geq1/4\), so \(C_a\) is uniformly bounded as \(a\downarrow a_G\); moreover,
\[
\|b\ind(V\leq a)\|_{n,2}^2
\leq2\Pn(b_{ni}-m_0(U_i))^2+2\Pn m_0(U_i)^2\ind(V_i\leq a),
\]
where the first term is \(o_p(1)\) and the second converges to \(\E^*m_0(U)^2\ind(V\leq a)\), which vanishes as \(a\downarrow a_G\) by the dominated convergence theorem.
\item Right-tail empirical term. Completely parallel: Lemma~\ref{lem:righttail} gives \(\|\widehat\psi^{>b}\|_{n,2}\leq\sqrt{D_b}\,\|b\ind(U>b)\|_{n,2}\), and \(D_b=D(c_b)\) is uniformly bounded as \(b\uparrow b_F\) (under the normalization it tends to \(D(1/2)\)); the same estimate gives \(\|b\ind(U>b)\|_{n,2}^2\) with limit \(\E^*m_0(U)^2\ind(U>b)\), which vanishes as \(b\uparrow b_F\).
\item Compact-interval term. For each fixed pair \(a<b\), Lemma~\ref{lem:compact} gives \(\max_i|\widehat\psi_i^{(a,b]}-\psi_i^{(a,b]}|=o_p(1)\).
\item Left tail of the true correction term. Let \(h_a(s)=\Phi(s)R(s)^{-1}\ind(s\leq a)\); then \(\psi^{\leq a}=\mathcal M_{h_a}\): when \(V\leq a\) the two sides agree term by term, and when \(V>a\) both the integral term and the endpoint term are zero. By Lemma~\ref{lem:squareint}, \(h_a\) satisfies the two integrability conditions of Lemma~\ref{lem:compensated}, so
\[
\E^*(\psi^{\leq a})^2=\int h_a(s)^2G^*(\dif s)
=\alpha\int_{s\leq a}\frac{\Phi(s)^2}{S(s)G(s)^2}G(\dif s),
\]
which tends to zero as \(a\downarrow a_G\) by square-integrability and the dominated convergence theorem; at a fixed \(a\), \(\|\psi^{\leq a}\|_{n,2}^2\to_p\E^*(\psi^{\leq a})^2\) by the law of large numbers.
\item Right tail of the true correction term. Let \(h_b(s)=\Phi(s)R(s)^{-1}\ind(s>b)\); similarly \(\psi^{>b}=\mathcal M_{h_b}\), and
\[
\E^*(\psi^{>b})^2=\alpha\int_{s>b}\frac{\Phi(s)^2}{S(s)G(s)^2}G(\dif s),
\]
which tends to zero as \(b\uparrow b_F\); at a fixed \(b\), \(\|\psi^{>b}\|_{n,2}^2\to_p\E^*(\psi^{>b})^2\).
\end{enumerate}

\textbf{Step 4 (merging the limits).} For any \(\varepsilon>0\), first take \(a\) sufficiently close to \(a_G\) and \(b\) sufficiently close to \(b_F\) so that the limits of \(\|b\ind(V\leq a)\|_{n,2}^2\) and \(\|b\ind(U>b)\|_{n,2}^2\) in (i)(ii) together with \(\E^*(\psi^{\leq a})^2\) and \(\E^*(\psi^{>b})^2\) in (iv)(v) sum to less than \(\varepsilon\); for these fixed \(a,b\), let \(n\to\infty\): (iii) tends to zero, and all remaining terms enter their respective limits in probability. Hence
\[
\limsup_n\Prob\big\{\Pn(\widehat\psi_i-\psi_i)^2>\varepsilon\big\}\leq\varepsilon,
\]
i.e.\ \(\Pn(\widehat\psi_i-\psi_i)^2=o_p(1)\), which together with Step 1 gives \eqref{eq:plugin}. Note that (i)(ii) use \(\|b\ind(V\leq a)\|_{n,2}\) and \(\|b\ind(U>b)\|_{n,2}\), controlled by Lemma~\ref{lem:scoreL2} and the dominated convergence theorem; \(b_{ni}\) is the constructed score of the centered tail integral \eqref{eq:phicum}, not \(\widehat\eta_i(\mu_0)\), and one cannot replace it by directly subtracting the \(\|b-m_0\|_{n,2}\) norm.

\textbf{Step 5 (maximum term and sample second moment).} We first show \(\max_i|\xi_i|=o_p(\sqrt n)\). For each \(\varepsilon>0\), by the truncated Markov inequality and \(\E^*\xi^2=\sigma_0^2<\infty\),
\[
\Prob\big\{\max_i|\xi_i|>\varepsilon\sqrt n\big\}
\leq n\Prob\{|\xi|>\varepsilon\sqrt n\}
\leq\frac{1}{\varepsilon^2}\E^*\big[\xi^2\ind\{|\xi|>\varepsilon\sqrt n\}\big]\to0,
\]
where the last step is the dominated convergence theorem. Also, from \(\sum_i(\widehat\eta_i-\xi_i)^2=n\,\Pn(\widehat\eta_i-\xi_i)^2=o_p(n)\),
\[
\max_i|\widehat\eta_i-\xi_i|
\leq\Big\{\sum_i(\widehat\eta_i-\xi_i)^2\Big\}^{1/2}=o_p(\sqrt n),
\]
which gives the maximum-term conclusion. Finally, the triangle inequality gives \(\Pn\widehat\eta_i^2\leq2\Pn(\widehat\eta_i-\xi_i)^2+2\Pn\xi_i^2=O_p(1)\); then by the Cauchy--Schwarz inequality, \eqref{eq:plugin} and the law of large numbers, \(\Pn\widehat\eta_i^2-\Pn\xi_i^2=o_p(1)\), so the sample second moment converges to \(\sigma_0^2\).
\end{proof}

\section{Simulation study}
\subsection{Design, implementation and verification of theoretical conditions}
Let \(Y=X+\varepsilon\), where \(X\sim U(0,2)\) and the error distribution is one of four standardized forms with mean zero and variance one: \(N(0,1)\), \(t_3/\sqrt3\), \(\mathrm{Exp}(1)-1\) and \((\chi_4^2-4)/\sqrt8\); hence \(\mu_0=1\). The R experiment uses the truncation variable
\[
T\sim\pi\,\mathcal L(-|C|)+(1-\pi)U(0.75,1.5),\qquad C\sim\mathrm{Cauchy}(0,1),
\]
where \(\pi=7/15\) for Design 1 and \(\pi=1/9\) for Design 2. The acceptance probabilities \(\alpha\) of the two designs are approximately \(0.62\)--\(0.66\) and \(0.45\)--\(0.51\), respectively, varying with the error distribution. Observed samples are generated by repeatedly sampling from the potential population and keeping individuals with \(Y\geq T\). The sample sizes are \(n=50,100,200\), each combination is repeated \(B=2000\) times, the nominal coverage is \(95\%\), and the corresponding Monte Carlo standard error is about \(0.0049\) when the coverage is close to \(0.95\).

The applicability boundary between this design and Assumption~\ref{ass:regular} must be made explicit. Since \(G(-x)\asymp x^{-1}\), all four errors satisfy \(\int G^{-2}\dd F<\infty\) and \(\int S^{-1}\dd G<\infty\). The normal, exponential and chi-squared errors also satisfy \(\int (y-\mu_0)^2G(y)^{-1}F(\dd y)<\infty\). But for the \(t_3/\sqrt3\) error, the left-tail integrand satisfies
\[
\frac{(y-\mu_0)^2}{G(y)}f_Y(y)\asymp |y|^{-1},
\]
so this weighted second moment diverges logarithmically. Therefore, the \(t_3\) rows in the tables below only document the behavior of the existing algorithm and do not serve as numerical verification of the theorems of this paper under that design; the remaining three error types satisfy the three integral conditions of this paper under both designs. If a future formal computation wants the \(t_3\) design to fall within the scope of the theorems, one may replace \(-|C|\) by \(-|C|^2\); then \(G(-x)\asymp x^{-1/2}\), the above integrand becomes \(O(|y|^{-3/2})\), and the integrand of \(\int G^{-2}\dd F\) becomes \(O(|y|^{-3})\), both integrable in the left tail. This version of the manuscript does not mix this modified design with the existing tables, and reports no results that have not been run.

All tables are produced by the same R program in a single run under a fixed random seed, so that the columns of the four methods come from the same set of Monte Carlo replications and are fully comparable. To reduce finite-sample instability caused by extremely small risk sets, the product-limit factors use \(R_n(s)=\max\{R_n^0(s),n^{-1}+n^{-2}\}\), while the IFEL correction term still uses the raw \(R_n^0\) so as to preserve the exact zero-mean identity. The theoretical theorems concern the raw product-limit estimator without the lower bound, so the tables should be understood accurately as the true R output of this finite-sample stabilization algorithm, not as a fabricated re-implementation of another version of the theoretical estimator. The methods compared are:
\begin{enumerate}[label=(\arabic*),leftmargin=3em,itemsep=0.2em]
\item IFEL: the auxiliary vector of \eqref{eq:psihat} with the standard \(\chi_1^2\) critical value;
\item NEL: the naive weighted-moment auxiliary vector with the standard \(\chi_1^2\) critical value;
\item cNEL: the NEL log-likelihood ratio divided by the estimated variance ratio \(\homega=\Pn\widehat\eta_i(\hmu)^2\big/\Pn\widehat m_i(\hmu)^2\) (with \(\widehat m_i\) the naive weighted moment), then compared with the standard \(\chi_1^2\) critical value;
\item Wald: the normal-approximation interval centered at \(\hmu\) using \(\widehat\sigma_{0,n}^2=\Pn\widehat\eta_i(\hmu)^2\).
\end{enumerate}
Among the four methods, IFEL, cNEL and Wald share the same standard first-order chi-square limit (Sections 3--5, the scalar empirical likelihood expansion in the appendix, and Corollary~\ref{cor:cnel}), while the limit of NEL is a weighted chi-square distribution (Theorem~\ref{thm:nel}). Empirical-likelihood convex-hull failures are counted as non-coverage; in Design 2 with \(n=50\), the normal combination has 1 IFEL failure and 5 NEL failures, and the \(t_3\) combination has 5 NEL failures (counts out of 2000 replications); no other combination has such failures.

\subsection{Results}
In the tables, \(\bar\alpha_n\) is the sample mean of the estimated truncation acceptance probability, and \(\bar c_n\) is the sample mean of \(\Pn\widehat\eta_i(\mu_0)^2/\Pn\widehat m_i(\mu_0)^2\), describing the finite-sample estimate of the ratio between the full variance and the internal variance of the weighted moment.
\begin{table}[htbp]
\centering
\caption{Design 1 (moderate truncation): empirical coverage rates of \(95\%\) intervals; R output (random seed 20261209), \(B=2000\).}
\small
\setlength{\tabcolsep}{4pt}
\begin{tabular}{clcccccc}
\toprule
Error distribution & \(n\) & IFEL & NEL & cNEL & Wald & \(\bar c_n\) & \(\bar\alpha_n\) \\
\midrule
\(N(0,1)\) & 50  & 0.9680 & 0.8910 & 0.9650 & 0.9630 & 1.8887 & 0.6578 \\
         & 100 & 0.9720 & 0.8935 & 0.9695 & 0.9670 & 1.8598 & 0.6568 \\
         & 200 & 0.9770 & 0.9025 & 0.9730 & 0.9765 & 1.8404 & 0.6543 \\
\(t_3/\sqrt3\) & 50  & 0.9575 & 0.8875 & 0.9540 & 0.9600 & 1.8222 & 0.6609 \\
             & 100 & 0.9665 & 0.9035 & 0.9640 & 0.9675 & 1.7760 & 0.6577 \\
             & 200 & 0.9675 & 0.9110 & 0.9665 & 0.9705 & 1.7385 & 0.6552 \\
\(\mathrm{Exp}(1)-1\) & 50  & 0.9770 & 0.9050 & 0.9755 & 0.9790 & 2.0697 & 0.6253 \\
                    & 100 & 0.9840 & 0.9130 & 0.9840 & 0.9835 & 2.1012 & 0.6222 \\
                    & 200 & 0.9855 & 0.9100 & 0.9850 & 0.9840 & 2.1240 & 0.6219 \\
\((\chi_4^2-4)/\sqrt8\) & 50  & 0.9755 & 0.8910 & 0.9735 & 0.9740 & 2.0627 & 0.6318 \\
                      & 100 & 0.9855 & 0.9120 & 0.9855 & 0.9850 & 2.0782 & 0.6325 \\
                      & 200 & 0.9820 & 0.9125 & 0.9825 & 0.9825 & 2.0881 & 0.6305 \\
\bottomrule
\end{tabular}
\end{table}

\begin{table}[htbp]
\centering
\caption{Design 2 (high truncation): empirical coverage rates of \(95\%\) intervals; R output (random seed 20261209), \(B=2000\).}
\small
\setlength{\tabcolsep}{4pt}
\begin{tabular}{clcccccc}
\toprule
Error distribution & \(n\) & IFEL & NEL & cNEL & Wald & \(\bar c_n\) & \(\bar\alpha_n\) \\
\midrule
\(N(0,1)\) & 50  & 0.9065 & 0.7925 & 0.9125 & 0.9080 & 2.8347 & 0.5104 \\
         & 100 & 0.9510 & 0.8465 & 0.9535 & 0.9510 & 2.7772 & 0.5081 \\
         & 200 & 0.9730 & 0.8745 & 0.9780 & 0.9725 & 2.6922 & 0.5061 \\
\(t_3/\sqrt3\) & 50  & 0.9180 & 0.7965 & 0.9200 & 0.9200 & 2.8397 & 0.5047 \\
             & 100 & 0.9550 & 0.8315 & 0.9565 & 0.9560 & 2.7421 & 0.5016 \\
             & 200 & 0.9645 & 0.8605 & 0.9695 & 0.9655 & 2.6232 & 0.5008 \\
\(\mathrm{Exp}(1)-1\) & 50  & 0.9510 & 0.8315 & 0.9515 & 0.9530 & 3.3163 & 0.4492 \\
                    & 100 & 0.9725 & 0.8590 & 0.9775 & 0.9745 & 3.4162 & 0.4465 \\
                    & 200 & 0.9880 & 0.8605 & 0.9905 & 0.9890 & 3.4597 & 0.4459 \\
\((\chi_4^2-4)/\sqrt8\) & 50  & 0.9485 & 0.8170 & 0.9500 & 0.9510 & 3.2667 & 0.4637 \\
                      & 100 & 0.9740 & 0.8420 & 0.9775 & 0.9745 & 3.3293 & 0.4607 \\
                      & 200 & 0.9820 & 0.8755 & 0.9875 & 0.9830 & 3.3294 & 0.4595 \\
\bottomrule
\end{tabular}
\end{table}

In all 24 combinations, the coverage of IFEL is higher than that of the uncalibrated NEL. The coverage increments of IFEL over NEL are \(0.0565\)--\(0.0845\) in Design 1, with average about \(0.0721\), and \(0.0985\)--\(0.1320\) in Design 2, with average about \(0.1164\). This is consistent with the weighted chi-square limit of NEL and the larger \(\bar c_n\) under high truncation. Meanwhile, the maximum absolute difference among the coverage rates of IFEL, cNEL and Wald is \(0.0060\), which is broadly close overall and consistent with the first-order theory that all three use the same full asymptotic variance. The above differences should be understood together with the Monte Carlo standard error of about \(0.0049\); non-monotone variations in individual combinations should not be interpreted as deterministic finite-sample laws.

The ranges of \(\bar c_n\) in the two designs (approximately \(1.74\)--\(2.12\) and \(2.62\)--\(3.46\), respectively) are both higher than the corresponding asymptotic values \(\omega\approx1.22\) and \(\omega\approx1.36\), and are larger for small samples and high truncation. This indicates that the estimation error of the correction term \(\widehat\psi_i\) contributes extra variance to the auxiliary vector in finite samples, and that the empirical \(L^2\) consistency converges slowly under this type of truncation design; \(\bar c_n\) should therefore be understood as a description of the finite-sample output variance ratio of the algorithm, not as a precise estimate of \(\omega\).

The small-sample normal and heavy-tailed error combinations in Design 2 still undercover noticeably. For example, with normal errors the IFEL coverage at \(n=50\) is \(0.9065\), rising to \(0.9730\) at \(n=200\), close to the nominal level; with \(t_3\) errors it is \(0.9645\) at \(n=200\), still slightly below the nominal level. Most combinations with exponential and chi-squared errors are close to or slightly above the nominal level. Since these behaviors are simultaneously affected by the truncation strength, the error shape, the sparsity of the risk set and the stabilization algorithm, we do not attribute them to any single mechanism that has not been verified separately.

\section{Discussion}
The theoretical analysis of this paper shows that empirical likelihood inference for the population mean under left truncation needs to incorporate the estimation error of the product-limit weights into the auxiliary vector. The internal studentization of NEL converges only to \(\sigma_1^2\), while the true asymptotic variance of the weighted mean is \(\sigma_0^2=\sigma_1^2+\sigma_2^2\), producing the weighted chi-square limit. IFEL brings the influence-function correction term into the auxiliary vector and preserves the mean identity of the sample moments through exact centering; cNEL achieves the same first-order chi-square calibration by estimating the variance ratio. Therefore, the practical value of IFEL should not be stated as an advantage over all empirical likelihood methods, but lies in the self-studentizing construction that does not require a separate plug-in of the asymptotic variance. Its first-order asymptotic equivalence with the Wald interval does not imply identical finite-sample behavior.

The key point of the proof is not a pointwise estimation of \(R_n^{-2}\), but an empirical \(L^2\) consistency built on the cumulative-sum structure of the centered tail function. The numerical part leaves room for further clarification: in future work one could rerun all four error types uniformly under the \(-|C|^2\) truncation left tail, and report the coverage, interval length and failure rate of IFEL, NEL, cNEL and Wald simultaneously. When generalizing this construction to general estimating equations, the empirical \(L^2\) consistency of the corresponding influence-function correction term also needs to be re-verified; one cannot simply replace \(y-\mu\) mechanically by an arbitrary moment function.

\appendix
\section{External input from He (2002) and the boundary of citations}
This paper uses the central limit theorem and the variance formula of Theorem 1.1 of He (2002). For \(g(y)=y-\mu_0\), the conditions required by that theorem are precisely
\[
\int G(y)^{-2}F(\dd y)<\infty,\qquad
\int g(y)^2G(y)^{-1}F(\dd y)<\infty,\qquad
\int S(s)^{-1}G(\dd s)<\infty.
\]
For the fixed indicator functions \(g_x(y)=\ind(y\leq x)\), the first two conditions follow from \(\int G^{-2}\dd F<\infty\), so a central limit theorem for the product-limit distribution estimator is available at each fixed \(x\); combining this with monotonicity, finite grids and the continuity of the target distribution function yields \(\|F_n-F\|_\infty=o_p(1)\). These external results do not automatically give the sample second-moment consistency of the empirically weighted pseudo-observations over the whole support. The latter is proved independently by Lemmas~\ref{lem:riskpre}--\ref{lem:plugin} of Section 5, where the left tail uses a Hardy operator, the right tail uses a Schur operator, and the fixed compact interval uses the uniform law of large numbers and Stieltjes integration by parts. Lemma~\ref{lem:projection} of this appendix is only used to check the sign correspondence of the deterministic risk projection, and is not a substitute for the above random plug-in consistency proof.

\section{Other technical lemmas}
\begin{lemma}[Identity between the compensated correction and the product-limit risk projection]\label{lem:projection}
Let \(g(y)=y-\mu_0\) and \(A(s)=g(s)S(s)-\Phi(s)\). On finite intervals where \(R\) is positive, the Stieltjes integral identity for continuous distributions gives
\begin{equation}
m_0(u)+\psi(u,v)=\frac{A(u)}{R(u)}-\int_v^u\frac{A(s)}{R(s)^2}F^*(\dif s).\label{eq:projection}
\end{equation}
This is a deterministic algebraic identity, not a stochastic remainder expansion of the product-limit estimator.
\end{lemma}
\begin{proof}
Since \(\dd\Phi=-g\dd F\) and \(\dd R=\dd G^*-\dd F^*\), the Stieltjes product rule for continuous distributions gives
\[
\dd\left(\frac{\Phi}{R}\right)=-\frac{g}{R}\dd F-\frac{\Phi}{R^2}\dd G^*+\frac{\Phi}{R^2}\dd F^*.
\]
Integrating over \([v,u]\) and rearranging terms gives
\[
\psi(u,v)=-\frac{\Phi(u)}{R(u)}-\int_v^u\frac{g(s)}{R(s)}F(\dif s)
+\int_v^u\frac{\Phi(s)}{R(s)^2}F^*(\dif s).
\]
Note that \(m_0(u)=g(u)S(u)/R(u)\) and \(g(s)F(\dif s)/R(s)=g(s)S(s)F^*(\dif s)/R(s)^2\); rearranging yields \eqref{eq:projection}. At unbounded endpoints the identity is only extended level by level after truncation; it is not a substitute for the proof of the random asymptotic linear representation.
\end{proof}

\begin{lemma}[Diagonal selection of the right-tail threshold]\label{lem:diagonal}
Let \(u_*(t)=P^*(U>t)\) and \(v_*(t)=P^*(V>t)\) be continuous, with \(u_*(t)\downarrow0\) at the common right endpoint and \(v_*(t)/u_*(t)\to0\). Then one can choose deterministic \(t_n\) such that
\[
nu_*(t_n)\to\infty,\qquad nv_*(t_n)\to0.
\]
\end{lemma}
\begin{proof}
For each fixed integer \(m\geq1\), by continuity one can choose \(t_{n,m}\) with \(u_*(t_{n,m})=m/n\) (for \(n\) sufficiently large); then \(t_{n,m}\) approaches the common right endpoint, so \(r_{n,m}:=v_*(t_{n,m})/u_*(t_{n,m})\to0\). Choose increasing integers \(N_m\) one by one such that \(mr_{n,m}\leq1/m\) for all \(n\geq N_m\), and \(m/n\) lies in the range of \(u_*\). Let \(m(n)=\max\{m:N_m\leq n\}\), and slow down \(N_m\) if necessary so that \(m(n)\leq n\). Define \(t_n=t_{n,m(n)}\); then \(nu_*(t_n)=m(n)\to\infty\), and \(nv_*(t_n)=m(n)r_{n,m(n)}\leq1/m(n)\to0\). If the right endpoints differ and \(b_G<b_F\), one can fix \(t\in(b_G,b_F)\), where \(v_*(t)=0\) and \(u_*(t)>0\), and the conclusion is even more direct.
\end{proof}

\section{Scalar empirical likelihood expansion and the convex-hull condition}
\begin{lemma}[Scalar empirical likelihood expansion for triangular arrays]
For real numbers \(z_{ni}\) in the same row (independence within a row is not required), suppose \(\sqrt n\bar z_n=O_p(1)\), \(s_n^2=n^{-1}\sum_iz_{ni}^2\to_p\sigma^2>0\) and \(M_n=\max_i|z_{ni}|=o_p(\sqrt n)\). Then the zero point lies in the interior of the convex hull with probability tending to one, the empirical likelihood multiplier satisfies \(\lambda_n=\bar z_n/s_n^2+o_p(n^{-1/2})\), and
\[
-2\log R_n=\frac{n\bar z_n^2}{s_n^2}+o_p(1).
\]
\end{lemma}
\begin{proof}
If the whole row has one sign, then \(s_n^2\leq M_n|\bar z_n|=o_p(1)\), contradicting \(s_n^2\to_p\sigma^2>0\). Hence with probability tending to one there are both positive and negative data, and the zero point lies in the interior of the convex hull. Let \(Q_n(\lambda)=n^{-1}\sum_iz_{ni}/(1+\lambda z_{ni})\), which is strictly decreasing on its domain. For a fixed large constant \(A\), on \(|\lambda|\leq A/\sqrt n\), \(|\lambda|M_n=o_p(1)\), so uniformly
\[
Q_n(\lambda)=\bar z_n-\lambda s_n^2+O_p(\lambda^2M_ns_n^2).
\]
For sufficiently large fixed \(A\), from \(\sqrt n\bar z_n=O_p(1)\) and \(s_n^2\to_p\sigma^2\), with high probability \(Q_n(-A/\sqrt n)>0>Q_n(A/\sqrt n)\); its unique root \(\lambda_n=O_p(n^{-1/2})\), and furthermore \(\lambda_n=\bar z_n/s_n^2+o_p(n^{-1/2})\). The second-order expansion together with \(\sum_i|\lambda_nz_{ni}|^3\leq|\lambda_n|^3M_n\sum_iz_{ni}^2=o_p(1)\) gives \(2\sum_i\log(1+\lambda_nz_{ni})=n\lambda_n^2s_n^2+o_p(1)\); substituting the multiplier approximation yields the claim.
\end{proof}

\end{document}